\documentclass[12pt]{amsart}
\usepackage[margin=1.7cm]{geometry}

\RequirePackage{amsthm,amscd,comment,mathtools}

\usepackage{kantlipsum}
\usepackage[all]{xy}
\usepackage{mathabx}
\usepackage{mathrsfs}
\usepackage{amsmath}
\usepackage{amsfonts}
\usepackage{amssymb}
\usepackage{graphicx}
\usepackage{tikz-cd}
\usepackage[colorinlistoftodos]{todonotes}
\usepackage[pagebackref,breaklinks,colorlinks,linkcolor=red,anchorcolor=red,citecolor=blue]{hyperref}

\usepackage{enumitem}

\usepackage{verbatim}
\usepackage{rotating}

\calclayout

\theoremstyle{definition}

\newtheorem{definition}{Definition}[section]
\newtheorem{remark}[definition]{Remark}

\theoremstyle{plain}

\newtheorem{theorem}[definition]{Theorem}
\newtheorem{proposition}[definition]{Proposition}
\newtheorem{corollary}[definition]{Corollary}
\newtheorem{lemma}[definition]{Lemma}

\newtheorem{example}[definition]{Example}
\numberwithin{equation}{subsection}

\newcommand{\Higgs}{\operatorname{Higgs}}
\newcommand{\id}{\mathrm{id}}
\newcommand{\Pic}{\operatorname{Pic}}
\newcommand{\Hom}{\operatorname{Hom}}

\newcommand{\End}{\operatorname{End}}

\newcommand{\Sym}{\operatorname{Sym}}

\newcommand{\Spa}{\operatorname{Spa}}
\renewcommand{\ker}{\operatorname{ker}}

\newcommand{\im}{\operatorname{im}}

\newcommand{\frakm}{{\mathfrak m}}

\newcommand{\frakX}{{\mathfrak X}}

\newcommand{\bB}{{\mathbb B}}

\newcommand{\bD}{{\mathbb D}}

\newcommand{\bG}{{\mathbb G}}

\newcommand{\bQ}{{\mathbb Q}}

\newcommand{\bX}{{\mathbb X}}

\newcommand{\bfC}{{\mathbf C}}

\newcommand{\calB}{{\mathcal B}}

\newcommand{\calE}{{\mathcal E}}
\newcommand{\calF}{{\mathcal F}}

\newcommand{\calH}{{\mathcal H}}
\newcommand{\calI}{{\mathcal I}}

\newcommand{\calL}{{\mathcal L}}

\newcommand{\calO}{{\mathcal O}}
\newcommand{\calP}{{\mathcal P}}
\newcommand{\calQ}{{\mathcal Q}}

\newcommand{\calU}{{\mathcal U}}
\newcommand{\calV}{{\mathcal V}}

\newcommand{\rC}{{\mathrm C}}

\newcommand{\rd}{{\mathrm d}}

\newcommand{\rH}{{\mathrm H}}

\newcommand{\rS}{{\mathrm S}}

\newcommand{\rZ}{{\mathrm Z}}

\newcommand{\BdRp}{{\mathbf{B}_{\mathrm{dR}}^+}}

\newcommand{\BBdRp}{{\bB_{\mathrm{dR}}^+}}           
     
\newcommand{\Exp}{{\mathrm{Exp}}}           

\newcommand{\Lie}{{\mathrm{Lie}}}           
\newcommand{\pr}{{\mathrm{pr}}}             

\newcommand{\Vect}{{\mathrm{Vect}}}         

\newcommand{\an}{{\mathrm{an}}}             
\newcommand{\can}{{\mathrm{can}}}           

\newcommand{\et}{{\mathrm{\acute{e}t}}}    
\newcommand{\proet}{{\mathrm{pro\acute{e}t}}}

\newcommand{\HT}{\mathrm{HT}} 
\newcommand{\HTlog}{\mathrm{HTlog}}  

\makeatletter

\title{Lift-independency of \texorpdfstring{$p$}{p}-adic Simpson correspondence}

\author{Xiangyu Pan}
\address{School of Mathematical Sciences, Peking University, Beijing, China}
\email{XiangyuPan@stu.pku.edu.cn}

\author{Jiahong Yu}
\address{Academy of Mathematics and Systems Science, Chinese Academy of Sciences, Beijing, China;  
Morningside Center of Mathematics, Chinese Academy of Sciences, Beijing, China}
\email{\nolinkurl{yu_jh@amss.ac.cn}}
\date{\today}

\begin{document}

\begin{abstract}
    Let $\bfC$ be a complete algebraically closed extension of $\bQ_p$, 
    and let $X$ be a smooth proper rigid analytic space over $\bfC$. 
    In our previous work, we introduced the notions of lift-independence 
    and cohomological lift-independence for Higgs bundles on $X$ 
    and showed that cohomological lift-independence of the generic fiber 
    is a necessary condition for integral lift-independence. 
    In this paper, we study the problem directly on rigid analytic varieties 
    and prove that lift-independence and cohomological lift-independence 
    are equivalent in the rational $p$-adic Simpson correspondence.
\end{abstract}

\maketitle

\section{Introduction}

\subsection{Main theorem}

As a $p$-adic analogue of the Simpson correspondence in complex geometry, 
the $p$-adic Simpson correspondence was first established by Faltings~\cite{Faltings2005Simpson} 
for curves and subsequently generalized by Heuer~\cite{Heuer2025_pAdicSimpson} 
to smooth proper rigid analytic spaces of arbitrary dimension. 
More precisely, let $\bfC$ be a complete algebraically closed extension of $\bQ_p$, 
and let $X$ be a smooth proper rigid analytic space over $\bfC$. 
Write $B_2=\BdRp/(\xi^2)$, where $\xi$ is a generator of the kernel of the natural 
surjection $\BdRp \to \bfC$. 
Fix a flat $B_2$-lifting $\bX$ of $X$ and an exponential $\Exp$ of $\bfC$. 
We have the following theorem.

\begin{theorem}[Faltings--Heuer]\label{intro:pAdicSimpson}
    There is an exact tensor equivalence between the category of pro-\'etale 
    vector bundles on $X$ and the category of Higgs bundles on $X$
    $$
        \rS_{\bX,\Exp}\colon
        \Vect(X_{\proet})
        \xrightarrow{\sim}
        \Higgs(X).
    $$
    If a vector bundle $\calV$ and a Higgs bundle $(E,\theta)$ correspond to 
    each other under this equivalence, then for any $i\geq 0$, 
    there is a natural isomorphism
    $$
        \rH^i_{\proet}(X,\calV)
        \cong
        \rH^i_{\mathrm{Dol}}(X,(E,\theta)).
    $$
\end{theorem}

In this paper, we study how the $p$-adic Simpson correspondence depends on 
the choice of the lifting $\bX$. 
Throughout the following discussion, we fix an exponential $\Exp$. 
We first recall two notions introduced in our previous work~\cite{PanYu26}.

\begin{definition}[Lift-independence (LI), {\cite[Definition~2.15]{PanYu26}}]
\label{intro:LI}
    Let $(E,\theta)$ be a Higgs bundle on $X$. 
    We say that $(E,\theta)$ is \emph{lift-independent} if for any two flat 
    $B_2$-liftings $\bX_1$ and $\bX_2$ of $X$, there exists an isomorphism 
    of pro-\'etale vector bundles
    $$
        \rS^{-1}_{\bX_1,\Exp}(E,\theta)
        \cong
        \rS^{-1}_{\bX_2,\Exp}(E,\theta).
    $$
\end{definition}

\begin{definition}[Cohomological lift-independence (CLI), 
{\cite[Definition~3.1]{PanYu26}}]
\label{intro:CLI}
    Let $(E,\theta)$ be a Higgs bundle on $X$, and denote by 
    $\calE nd(E,\theta)$ the sheaf of endomorphisms of $E$ commuting with $\theta$. 
    Contraction with the Higgs field $\theta$ gives rise to a morphism of sheaves
    $\iota_\theta\colon T_X(1)\to\calE nd(E,\theta)$. 
    We say that $(E,\theta)$ is \emph{cohomologically lift-independent} 
    if the induced map on cohomology
    $$
        \rH^1(\iota_\theta)\colon
        \rH^1(X,T_X(1))
        \longrightarrow
        \rH^1(X,\calE nd(E,\theta))
    $$
    is zero.
\end{definition}

In this paper, we prove the following theorem.

\begin{theorem}[Main theorem]\label{thm:LI_equiv_CLI}
    Let $X$ be a smooth proper rigid analytic space over $\bfC$, 
    and let $(E,\theta)$ be a Higgs bundle on $X$. 
    Then $(E,\theta)$ is lift-independent if and only if it is 
    cohomologically lift-independent.
\end{theorem}

In our previous work~\cite[Theorem~2.20]{PanYu26}, 
we established a necessary condition for lift-independence in the integral setting. 
Let $\frakX$ be a smooth proper formal scheme over $\calO_{\bfC}$ 
admitting a flat $A_2$-lifting. 
If a $\frac{1}{p-1}$-Hitchin-small Higgs bundle on $\frakX$ is integrally 
lift-independent, then its generic fiber is cohomologically lift-independent. 
In the present paper, we compare flat $B_2$-liftings of $X$ directly in the 
rational $p$-adic Simpson correspondence, without choosing a formal model 
or imposing any smallness condition on the Higgs field. 
In this setting, Theorem~\ref{thm:LI_equiv_CLI} gives a necessary and sufficient 
condition for lift-independence and, more generally, characterizes when two 
liftings give rise to isomorphic pro-\'etale vector bundles.

\begin{remark}[An analogy with complex geometry]
    We point out that cohomological lift-independence is not peculiar to the 
    $p$-adic Simpson correspondence. 
    Fix a closed oriented surface $\Sigma$ of genus $g\geq 2$ and an irreducible 
    representation $\rho\colon\pi_1(\Sigma)\to\mathrm{GL}_n(\mathbb{C})$. 
    As the complex structure $Y$ varies over the Teichm\"uller space $\mathcal{T}_g$, 
    the Higgs bundles $(F_Y,\varphi_Y)$ corresponding to $\rho$ give rise to 
    a real analytic section of the relative Dolbeault moduli space. 
    By Hu--Sun--Zuo~\cite[Theorem~A(ii)]{HuSunZuo26} 
    and~\cite[Remark~1.9]{PanYu26}, this section is holomorphic if and only if 
    $\rH^1(\iota_{\varphi_Y})=0$ for every $Y\in\mathcal{T}_g$. 
    Theorem~\ref{thm:LI_equiv_CLI} shows that in the $p$-adic setting, 
    the analogous cohomological condition precisely characterizes lift-independence. 
    At present, we do not know whether there is an intrinsic connection between 
    these two geometric interpretations of the same cohomological condition 
    in complex and $p$-adic geometry.
\end{remark}

\subsection{Structure of the paper}

In Section~\ref{sec:recollection_pAdicSimpson}, we recall Heuer's construction 
of the $p$-adic Simpson correspondence. 
In Section~\ref{sec:LI_to_CLI}, we prove our main theorem 
(Theorem~\ref{thm:LI_equiv_CLI}) and deduce that lift-independence is preserved 
under scalar multiplication of the Higgs field.

\subsection*{Acknowledgments}

The authors are grateful to Daxin Xu and Yupeng Wang for valuable discussions.

\subsection*{AI disclosure}

The proof of our main result, Theorem~\ref{thm:LI_equiv_CLI}, 
was obtained through discussion between the authors 
and ChatGPT 6.2 Astra. 
The authors organized and wrote up the proof provided by ChatGPT 
and take full responsibility for the correctness of this paper.

\section*{Notation and Conventions}

Fix a prime number $p$. 
Let $\bfC$ be an algebraically closed perfectoid field over $\bQ_{p}$. 
Let $\calO_{\bfC}$ be its ring of integers and let $\frakm_{\bfC}$ be its maximal ideal. 
For any positive integer $n$, we set $B_{n}=\BdRp/(\xi^n)$, where $\xi$ is a generator of $\ker(\theta:\BdRp \to \bfC)$. 

The $p$-adic exponential is defined as the continuous group isomorphism 
$$ \exp : p^\alpha \frakm_{\bfC} \to 1 +  p^\alpha \frakm_{\bfC}, \quad x \mapsto \sum_{n=0}^\infty \frac{x^n}{n!}$$ 
where $\alpha=\frac{1}{p-1}$ for $p \geq 3$ and $\alpha = 2$ for $p=2$. 
The $p$-adic logarithm is defined as 
$$ \log : 1 + \frakm_{\bfC} \to \bfC , \quad x \mapsto \sum_{n=1}^\infty (-1)^{n+1}\frac{(x-1)^n}{n}$$ 
and it is surjective because $\bfC$ is algebraically closed.  

By a rigid analytic space over $\bfC$, we mean an adic space locally of topologically finite type over $\Spa ( \bfC, \calO_{\bfC} )$ in the sense of Huber. 
For any rigid analytic space $X$, 
let $X_{\proet}$ be the flattened pro-\'etale site of $X$ equipped with the completed structure sheaf $\widehat{\calO}_{X}$, 
let $X_{\et}$ be the \'etale site of $X$, and let $X_{\an}$ be the analytic site of $X$. 
We denote by 
$$ \lambda : X_{\proet} \to X_{\an}, \quad \nu: X_{\proet} \to X_{\et}$$
the natural morphisms of sites. 

For any smooth rigid analytic space $X$ over $\bfC$, let $\Omega_{X} = \Omega^1_{X/\bfC}$ and $T_{X}=\Omega_{X}^\vee$.

\section{Recollections on the \texorpdfstring{$p$}{p}-adic Simpson correspondence}\label{sec:recollection_pAdicSimpson}

In this section, we review the $p$-adic Simpson correspondence in \cite{Heuer2025_pAdicSimpson}.  

\begin{definition}\label{def:proet_Picard_functor}
    Let $B$ be a commutative coherent $\calO_{X}$-algebra and let $\calB=\nu^*B$ be its pullback to $X_{\proet}$. 
    The pro-\'etale Picard functor of $B$ 
    $$ \Pic_{\calB,\proet}: \mathrm{Rig}^{\mathrm{sm,op}}_{\bfC,\et} \xrightarrow[]{} \mathrm{Ab}$$
    is defined as the \'etale sheafification of the presheaf 
    $$ S \mapsto \rH^1_{\proet}(X\times S ,\calB^\times)/\rH^1_{\proet}(S ,\pi_{S*}\calB^\times).$$
    Here $\pi_{S}:X \times S \to S$ is the natural projection. 
\end{definition}

\begin{theorem}\cite[Theorem~2.4]{Heuer2025_pAdicSimpson}\label{thm:HodgeTate_sequence_via_proet_Picard}
    Let $X$ be a smooth proper rigid analytic space over $\bfC$. 
    Let $B$ be a coherent $\calO_{X}$-algebra on $X_{\et}$, and let $X'=\Spa_{X}(B)$. 
    \begin{enumerate}
        \item There is a canonical short exact sequence of abelian sheaves on $ \mathrm{Rig}^{\mathrm{sm}}_{\bfC,\et}$
        $$ 0 \to \Pic_{X'} \xrightarrow[]{} \Pic_{\calB,\proet} \xrightarrow[]{\HTlog_{B}} \rH^0(X,B\otimes \Omega_{X} (-1))\otimes\bG_{\mathrm a} \to 0.$$
        \item The sequence in (1) is split over an open subgroup of $\rH^0(X,B\otimes \Omega_{X} (-1))\otimes\bG_{\mathrm a}$. 
        
        Assume furthermore that the rigid analytic Picard functor $\Pic_{X'}$ is representable by a rigid analytic group. 
        
        \item The sequence in (1) is representable by a sequence of rigid analytic groups. 
        \item The induced sequence of Lie algebras is canonically isomorphic to the Hodge--Tate sequence of $B$
        $$ 0 \xrightarrow[]{} \rH^1(X,B) \xrightarrow[]{} \rH_{\proet}^1(X,\calB) \xrightarrow[]{\mathrm{HT}_{B}} \rH^0(X,B\otimes \Omega_{X} (-1)) \xrightarrow[]{} 0.$$
        \item The multiplication map $[p]$ on the identity component of $\Pic_{\calB,\proet}$ is finite \'etale.
    \end{enumerate}
\end{theorem}

\begin{definition}[{\cite[Definition~2.12]{Heuer2025_pAdicSimpson}}]\label{def:HiggsTate_torsor}
    Let $X/\bfC$ be a smooth rigid space and let $\bX$ be a flat $B_{2}$-lifting of $X$. 
    Via the homeomorphism $|X|=|\bX|$ induced by 
    $$ X = \Spa(\bfC) \times_{\Spa(B_{2})} \bX \hookrightarrow \bX,$$
    we may regard $\calO_{\bX}$ as a sheaf on $X_{\an}$. 
    The pro-\'etale sheaf $\calL_{\bX}$ is defined as the subsheaf of $\calH om(\lambda^{-1}\calO_{\bX},\BBdRp/\xi^2)$ on $X_{\proet}$ consisting of homomorphisms $\tilde{\varphi} : \lambda^{-1}\calO_{\bX} \to \BBdRp/\xi^2$ of sheaves of $B_{2}$-algebras on $X_{\proet}$, 
    making the following diagram commutative: 
    $$
    \begin{tikzcd}
        \lambda^{-1}\calO_{\bX} \arrow[r,"\tilde{\varphi}"] \arrow[d]
        & \BBdRp/\xi^2 \arrow[d] \\
        \lambda^{-1}\calO_{X} \arrow[r]
        & \widehat{\calO}_{X_{\proet}}.
    \end{tikzcd}
    $$
\end{definition}

\begin{remark}
    By \cite[Proposition~7.4.4]{Guo2023HodgeTate}, such a flat $B_{2}$-lifting $\bX$ always exists for a smooth proper $X$. 
\end{remark}

\begin{lemma}[{\cite[Lemma~2.13]{Heuer2025_pAdicSimpson}}]
    The sheaf $\calL_{\bX}$ is a $\nu^*T_{X}(1)$-torsor on $X_{\proet}$ and is functorial in $(X,\bX)$.
\end{lemma}

The pro-\'etale sheaf $\calL_{\bX}$ is called the Higgs--Tate torsor associated to the flat $B_{2}$-lifting $\bX$.

\begin{definition}[{\cite[Definition~2.14]{Heuer2025_pAdicSimpson}}]\label{def:pushout_HiggsTate_torsor}
    Let $X$ be a smooth rigid analytic space over $\bfC$, and let $\bX$ be a flat $B_{2}$-lifting of $X$. 
    Let $B$ be a coherent $\calO_{X}$-module on $X_{\et}$. 
    For any 
    $$\theta \in \rH^0(X, B \otimes \Omega_{X}(-1)) = \Hom(T_{X}(1),B),$$ 
    we obtain an associated pro-\'etale $\calB$-torsor as the pushout along $\nu^*\theta$, 
    $$ \calL_{\bX,B,\theta} = \calL_{\bX} \times^{\nu^*T_{X}(1)} \nu^*B.$$
\end{definition}

\begin{proposition}[{\cite[Proposition~2.15]{Heuer2025_pAdicSimpson}}]\label{prop:HodgeTate_split}
    Let $X/\bfC$ be a smooth rigid space and let $\bX$ be a flat $B_{2}$-lifting of $X$. 
    Let $B$ be a coherent $\calO_{X}$-module. 
    The map 
    \begin{align*}
        s_{\bX,B} : \rH^0(X, B\otimes \Omega_{X}(-1)) &\xrightarrow[]{} \rH^1_{\proet}(X,\nu^*B) \\ 
        \theta & \mapsto [\calL_{\bX,B,\theta}]
    \end{align*}
    is a section of the Hodge--Tate map $\HT_{B}$ in Theorem~\ref{thm:HodgeTate_sequence_via_proet_Picard}. 
    The map $s_{\bX,B}$ is functorial in $\bX$ and $B$. 
\end{proposition}

Then we recall the exponential map of commutative rigid analytic groups. 

\begin{definition}[{\cite[Definition~3.19]{Heuer2025_pAdicSimpson}}]
    An exponential for $\bfC$ is a group homomorphism $\Exp: \bfC \to 1 + \frakm_{\bfC}$ such that:  
    \begin{enumerate}
        \item $\Exp$ is a section of $\log : 1 + \frakm_{\bfC} \to \bfC$. 
        \item $\Exp|_{p^\alpha\frakm_{\bfC}} = \exp$. 
    \end{enumerate}
\end{definition}

Such continuous extensions always exist by \cite[Lemma~6.2]{Heuer_Werner_Zhang_2026}. 
The choice of $\Exp$ induces sections of logarithms of commutative rigid analytic groups.

\begin{proposition}[{\cite[Theorem~6.12]{Heuer_Werner_Zhang_2026}}]\label{prop:Exp_induce_ExpG}
    Let $G/\bfC$ be a locally $p$-divisible commutative rigid group. 
    Then any exponential $\Exp : \bfC \to 1 + \frakm_{\bfC}$ induces a continuous section 
    $$ \Exp_{G} : \Lie(G) \xrightarrow[]{} \widehat{G}(\bfC) \subset G(\bfC)$$
    of the logarithm. 

    For fixed $\Exp$, the section $\Exp_{G}$ is functorial in $G$. 
\end{proposition}

However, it is unknown whether the pro-\'etale Picard functor $\Pic_{\calB,\proet}$ is representable by a rigid analytic group. 
In order to resolve the representability issue and apply Proposition~\ref{prop:Exp_induce_ExpG}, 
Heuer constructed reductions of structure groups of $\Pic_{\calB,\proet}$, which are always representable. 

\begin{definition}[{\cite[Definition~3.1]{Heuer2025_pAdicSimpson}}]\label{def:reduction_structure_group}
    According to \cite[Lemma~2.7, Lemma~2.8 and \S3.1]{Heuer2025_pAdicSimpson}, there is a natural map of abelian sheaves
    $$ \exp : \calB \to \calB^{\times}[\frac{1}{p}].$$
    Let $\bX $ be a $B_{2}$-lifting of $X$. 
    By Definition~\ref{def:pushout_HiggsTate_torsor}, we obtain a pro-\'etale $\calB$-torsor $\calL_{\bX,B}$ over 
    $$ X \times (\rH^0(X,\Omega_{X}(-1) \otimes B) \otimes \bG_{\mathrm a}).$$
    After pushout along the exponential map, we obtain a pro-\'etale $\calB^{\times}[\frac{1}{p}]$-torsor 
    $$\calL_{\bX,B}^{\exp} = \calL_{\bX,B} \times^{\calB} \calB^{\times}[\frac{1}{p}].$$
    Then $\calL_{\bX,B}^{\exp}$ is identified with a morphism 
    $$e_{\bX} : \rH^0(X,\Omega_{X}(-1) \otimes B) \otimes \bG_{\mathrm a} \xrightarrow[]{} \Pic_{\calB,\proet}[\frac{1}{p}],$$
    which is a natural splitting of the logarithmic Hodge--Tate map 
    $$ \HTlog[\frac{1}{p}] : \Pic_{\calB,\proet}[\frac{1}{p}] \to \rH^0(X,\Omega_{X}(-1) \otimes B) \otimes \bG_{\mathrm a}$$
    by Proposition~\ref{prop:HodgeTate_split}.
\end{definition}

\begin{theorem}[{\cite[Theorem~3.2]{Heuer2025_pAdicSimpson}}]\label{thm:exactSequence_of_reduction}
    Consider the sheaf of abelian groups
    $$\calP_{\bX} = \calP_{\bX,B}= \ker\left(\Pic_{\calB,\proet} \xrightarrow[]{\can - e_{\bX}\circ \HTlog} \Pic_{\calB,\proet}[\frac{1}{p}]\right).$$
    Then the natural morphisms define a morphism of short exact sequences
    $$
    \begin{tikzcd}
        0 \arrow[r] 
        & \Pic_{X'}[p^\infty] \arrow[r] \arrow[d]
        & \calP_{\bX} \arrow[r,"\HTlog"] \arrow[d]
        & \rH^0(X,\Omega_{X}(-1) \otimes B) \otimes \bG_{\mathrm a} \arrow[r] \arrow[d]
        & 0 \\
        0 \arrow[r] 
        & \Pic_{X'} \arrow[r] 
        & \Pic_{\calB,\proet} \arrow[r,"\HTlog"] 
        & \rH^0(X,\Omega_{X}(-1) \otimes B) \otimes \bG_{\mathrm a} \arrow[r] 
        & 0.
    \end{tikzcd}
    $$
    The first row is always representable by a short exact sequence of rigid groups. 
    In particular, the Lie algebra of $\calP_{\bX}$ is $\Lie(\calP_{\bX})=\rH^0(X,B\otimes \Omega_{X}(-1))$. 
    The identity component $\calP_{\bX}^0$ is $p$-divisible and the morphism $\HTlog : \calP_{\bX}^0 \to \rH^0(X,\Omega_{X}(-1) \otimes B) \otimes \bG_{\mathrm a}$ is still surjective.
\end{theorem}

Now we get a much smaller moduli space of pro-\'etale $\calB^\times$-torsors, which is always representable. 
The choice of $\Exp : \bfC \to 1 + \frakm_{\bfC}$ thus induces an exponential map 
$$ \Exp_{\calP_{\bX}} : \rH^0(X,\Omega_{X}(-1) \otimes B) = \Lie(\calP_{\bX}) \to \calP_{\bX}(\bfC) \subset \rH^1_{\proet}(X,\calB^\times).$$
For each $\theta \in \rH^0(X,\Omega_{X}(-1) \otimes B)$, this construction gives an isomorphism class $\Exp(\theta)$ of invertible $\calB$-modules.

\begin{definition}[{\cite[Definition 3.21]{Heuer2025_pAdicSimpson}}]\label{def:tautologicalSection}
    Let $X$ be a smooth rigid space, and let $B$ be a $\Sym_{\calO_{X}}(T_{X}(1))$-algebra. 
    The induced $\calO_{X}$-linear morphism $T_{X}(1) \to B$ dualizes to a section
    $$\tau_{B} \in \Hom(\calO_{X}, B \otimes \Omega_{X}(-1)) = \rH^0(X, B \otimes \Omega_{X}(-1)),$$
    which is called the tautological section.
\end{definition}

\begin{theorem}[{\cite[Theorem~3.22]{Heuer2025_pAdicSimpson}}]\label{thm:invertibleSheaf_via_Exp}
    Let $X$ be a smooth proper rigid analytic space over $\bfC$. 
    Let $\bX$ be a flat $B_{2}$-lifting of $X$ and let $\Exp$ be an exponential of $\bfC$. 
    Then there is a way to associate to any $\calO_{X}$-coherent $\calO_{X}$-torsion-free $\Sym_{\calO_{X}}(T_{X}(1))$-algebra $B$ an invertible $\nu^*B$-module $\calL_{\bX,\Exp,B}$ on $X_{\proet}$ in such a way that the following conditions hold: 
    \begin{enumerate}
        \item We have $[\calL_{\bX,\Exp,B}]=\Exp_{\calP_{\bX}}(\tau_{B})$. In particular, $\HTlog([\calL_{\bX,\Exp,B}]) = \tau_{B}$. 
        \item $\calL_{\bX,\Exp,B}$ is functorial in $B$. 
        \item $\calL_{\bX,\Exp,B}$ is functorial in $(X,\bX,\bfC,\Exp)$. 
        \item $\calL_{\bX,\Exp,B}$ is symmetric monoidal in $B$. 
    \end{enumerate}
\end{theorem}

To apply Theorem~\ref{thm:invertibleSheaf_via_Exp} to the $p$-adic Simpson correspondence, 
we need to construct a canonical $\calO_{X}$-torsion-free coherent $\calO_{X}$-algebra from each Higgs bundle. 
This is called the associated spectral algebra.

\begin{definition}\label{def:contraction_with_Higgs_field}
    Let $X$ be a smooth rigid analytic space over $\bfC$, and let $(\calE,\theta)$ be a Higgs bundle on $X$. 
    The contraction $\iota_{\theta}:T_{X}(1) \to \calE nd(\calE)$ with the Higgs field $\theta$ is the composition
    $$
        T_{X}(1) \xrightarrow[]{\mathrm{coev} \otimes 1}
        \calE^\vee \otimes \calE \otimes T_{X}(1) 
        \xrightarrow[]{1 \otimes \theta \otimes 1} 
        \calE^\vee \otimes \calE \otimes \Omega_{X}(-1) \otimes T_{X}(1)
        \xrightarrow[]{1 \otimes 1 \otimes \mathrm{ev}}
        \calE^\vee \otimes \calE \cong   \calE nd(\calE).
    $$
    By $\theta \wedge \theta = 0$, we obtain a morphism $\iota_{\theta}:T_{X}(1) \to \calE nd(\calE,\theta)$, whose image is in the center of the target.
\end{definition}

\begin{definition}[{\cite[Definition~4.1]{Heuer2025_pAdicSimpson}}]\label{def:spectralAlgebra_associatedTo_HiggsBundle}
    Let $(\calE,\theta)$ be a Higgs bundle on $X$. 
    By the universal property of the symmetric algebra, $\iota_{\theta}$ induces a morphism of $\calO_{X}$-algebras 
    $$ \rho_{\theta}: \Sym_{\calO_{X}}(T_{X}(1)) \to \calE nd(\calE,\theta) . $$
    The image 
    $$B_{\theta} = \im(\rho_{\theta}) = \Sym_{\calO_{X}}(T_{X}(1))/\ker(\rho_{\theta}) $$
    is called the spectral algebra associated to the Higgs bundle $(\calE,\theta)$. 

    The underlying vector bundle $\calE$ has a canonical $B_{\theta}$-module structure, and $\calE nd_{B_{\theta}}(\calE)=\calE nd(\calE,\theta)$.

    The tautological section $\tau_{B_{\theta}} \in \rH^0(X, B_{\theta} \otimes \Omega_{X}(-1))$ as defined in Definition \ref{def:tautologicalSection} is also denoted by $\tau_{\theta}$. 
    The invertible $\nu^*B_{\theta}$-module $\calL_{B_{\theta}}$ as defined in Theorem~\ref{thm:invertibleSheaf_via_Exp} is also denoted by $\calL_{\theta}$. 
\end{definition}

Now we are ready to state the $p$-adic Simpson correspondence of Heuer. 

\begin{theorem}[{\cite[Theorem~5.1]{Heuer2025_pAdicSimpson}}]\label{thm:pAdicSimpson_Heuer}
    Let $X/\bfC$ be a smooth proper rigid space. 
    Let $\bX$ be a flat $B_{2}$-lifting of $X$ and let $\Exp$ be an exponential of $\bfC$. 
    \begin{enumerate}
        \item The $p$-adic Simpson functor 
        \begin{align*}
            \rS_{\bX,\Exp}^{-1} : \Higgs(X) & \xrightarrow[]{\sim} \Vect(X_{\proet}) \\
            (\calE,\theta) & \mapsto \nu^*\calE \otimes_{\nu^*B_{\theta}} \calL_{\theta}
        \end{align*}
        is an exact tensor equivalence of categories. 
        Here $B_{\theta}$ and $\calL_{\bX,\Exp,\theta}$ are defined as in Definition~\ref{def:spectralAlgebra_associatedTo_HiggsBundle} and Theorem~\ref{thm:invertibleSheaf_via_Exp}. 
        \item The equivalence $\rS_{\bX,\Exp}^{-1}$ is natural in $(X, \bX, \bfC, \Exp)$. 
    \end{enumerate}
\end{theorem}

\section{Proof of the main theorem}\label{sec:LI_to_CLI}

Throughout this section, fix an exponential $\Exp$ of $\bfC$.

Since the construction of the $p$-adic Simpson functors relies on the choice of a flat $B_{2}$-lifting, the following definition arises naturally: 

\begin{definition}[{\cite[Definition~2.15]{PanYu26}}]\label{def:LI_Higgs_bundle}
    Let $X$ be a smooth proper rigid analytic space over $\bfC$, 
    and let $(\calE,\theta)$ be a Higgs bundle on $X$. 
    The Higgs bundle $(\calE,\theta)$ is said to be lift-independent if for any two flat $B_{2}$-liftings $\bX_{1}$ and $\bX_{2}$ of $X$, 
    there exists an isomorphism of pro-\'etale vector bundles
    $$ \rS_{\bX_{1},\Exp}^{-1}(\calE,\theta) \cong \rS^{-1}_{\bX_{2},\Exp}(\calE,\theta).$$
\end{definition}

There are trivial examples of lift-independent Higgs bundles. 

\begin{example}\label{eg:LI_infinitesimalRigid}
    Let $X/\bfC$ be a smooth proper rigid space such that $\rH^1(X,T_{X}(1))=0$. 
    Then any Higgs bundle on $X$ is lift-independent. 
\end{example}
\begin{proof}
    By Proposition~\ref{prop:deformationTheory} below, $X$ has only one flat $B_{2}$-lifting up to isomorphism. 
    Thus, any Higgs bundle on $X$ is lift-independent. 
\end{proof}

\begin{example}\label{eg:LI_vanishHiggsField}
    Let $X$ be a smooth proper rigid analytic space over $\bfC$ and let $\calE$ be an analytic vector bundle on $X$. 
    Then the Higgs bundle $(\calE,0)$ on $X$ is lift-independent. 
\end{example}
\begin{proof}
    By the construction of the $p$-adic Simpson correspondence, for any flat $B_{2}$-lifting $\bX$ of $X$, we have 
    $$ \rS^{-1}_{\bX,\Exp}(\calE,0) \cong  \nu^* \calE.$$
    So $(\calE,0)$ is lift-independent. 
\end{proof}

The main goal of this section is to prove that lift-independence is equivalent to the following cohomological condition.   

\begin{definition}[{\cite[Definition~3.1]{PanYu26}}]\label{def:CLI_Higgs_bundle}
    Let $X/\bfC$ be a smooth rigid space and let $(\calE,\theta)$ be a Higgs bundle on $X$. 
    The Higgs bundle $(\calE,\theta)$ is said to be cohomologically lift-independent if the homomorphism 
    $$ \rH^1(\iota_{\theta}) : \rH^1(X,T_{X}(1)) \xrightarrow[]{} \rH^1(X,\calE nd (\calE,\theta))$$
    is zero. Here 
    $$ \iota_{\theta}: T_{X}(1) \to \calE nd(\calE, \theta)$$
    is the contraction with the Higgs field $\theta$. 
\end{definition}

By definition, there are trivial examples of cohomologically lift-independent Higgs bundles. 

\begin{example}\label{eg:CLI_Higgs}
    Let $X$ be a smooth rigid analytic space over $\bfC$. 
    \begin{enumerate}
        \item If $\rH^1(X,T_{X}(1))=0$, any Higgs bundle on $X$ is cohomologically lift-independent. 
        \item For any vector bundle $\calE$ on $X$, the Higgs bundle $(\calE,0)$ on $X$ is cohomologically lift-independent. 
    \end{enumerate}
\end{example}

To compare the $p$-adic Simpson correspondences attached to different liftings, 
we first compare their induced splittings of the Hodge--Tate sequence.

\begin{proposition}\label{prop:deformationTheory}
    Let $X/\bfC$ be a smooth rigid space, and let $\bX_{1}$ and $\bX_{2}$ be two flat $B_{2}$-liftings of $X$. 
    Let $L_{\bX_{1},\bX_{2}}$ be the subsheaf of $\calH om(\calO_{\bX_{1}},\calO_{\bX_{2}})$ on $X_{\et}$ consisting of homomorphisms $\tilde{\varphi} : \calO_{\bX_{1}} \to \calO_{\bX_{2}}$ of sheaves of $B_{2}$-algebras on $X_{\et}$, 
    making the following diagram commutative: 
    $$
    \begin{tikzcd}
        \calO_{\bX_{1}} \arrow[rr,"\tilde{\varphi}"] \arrow[dr]
        &
        & \calO_{\bX_{2}}\arrow[dl] \\
        &\calO_{X}
    \end{tikzcd}.
    $$ 
    Then the sheaf $L_{\bX_{1},\bX_{2}}$ is an \'etale $T_{X}(1)$-torsor. 

    Let $\bX_{0}$ be a flat $B_{2}$-lifting of $X$. 
    Then 
    \begin{align*}
        \{\text{isomorphism classes of flat } B_{2} \text{-liftings of } X\} & \to \rH^1(X,T_{X}(1)) \\
        [\bX] & \mapsto [L_{\bX_{0},\bX}]
    \end{align*}
    is a bijection.
\end{proposition}

For the description of the difference of two liftings by local isomorphisms, 
see \cite[Proposition~2.12(b) and \S2.13]{IllusieFrobeniusHodge} for schemes and \cite[\S2.2.2(1)]{XuZhu2026} for curves.
The proof in rigid analytic geometry is similar. 

\begin{lemma}\label{lem:HiggsTate_difference}
    Let $X/\bfC$ be a smooth rigid analytic space and let $\bX_{1}$ and $\bX_{2}$ be two flat $B_{2}$-liftings of $X$. 
    There is a canonical isomorphism of $\nu^*T_{X}(1)$-torsors 
    $$ \nu^* L_{\bX_{1},\bX_{2}} \cong \calI som_{\nu^*T_{X}(1)}(\calL_{\bX_{2}},\calL_{\bX_{1}}),$$
    where $\nu^*T_{X}(1)$ acts on $\calI som_{\nu^*T_{X}(1)}(\calL_{\bX_{2}},\calL_{\bX_{1}})$ by translation on the target. 
    In particular, 
    $$  \nu^*[L_{\bX_{1},\bX_{2}}] = [\calL_{\bX_{1}}] - [\calL_{\bX_{2}}] \quad \text{in} \quad \rH^1_{\proet}(X,\nu^*T_{X}(1)).$$
\end{lemma}
\begin{proof}
    For any $U \in X_{\proet}$, any $\tilde{\varphi} \in \Gamma(U,\nu^*L_{\bX_{1},\bX_{2}})$ and any $\tilde{\psi} \in \Gamma(U,\calL_{\bX_{2}})$, 
    the composition $\tilde{\psi} \circ  \tilde{\varphi}: \nu^{-1}\calO_{\bX_{1}}|_{U} \to \BBdRp/\xi^2|_{U} $  belongs to $\Gamma(U,\calL_{\bX_{1}})$ by definition. 
    The composition is clearly $\nu^*T_{X}(1)$-equivariant, so this yields a canonical $\nu^*T_{X}(1)$-equivariant morphism 
    $$ \nu^* L_{\bX_{1},\bX_{2}} \to \calI som_{\nu^*T_{X}(1)}(\calL_{\bX_{2}},\calL_{\bX_{1}}) .$$
    Since both the source and the target are $\nu^*T_{X}(1)$-torsors, this is an isomorphism. 
\end{proof}

\begin{lemma}\label{lem:LI_to_CLI_preliminary}
    Let $X$ be a smooth proper rigid analytic space over $\bfC$, and let $(\calE,\theta)$ be a Higgs bundle on $X$. 
    Let $\bX_{1}$ and $\bX_{2}$ be two flat $B_{2}$-liftings of $X$. 
    Then there exists an invertible $B_{\theta}$-module $L_{\bX_{1},\bX_{2},\Exp}$ such that 
    $$ \nu^*L_{\bX_{1},\bX_{2},\Exp} \cong \calL_{\bX_{1},\Exp,B_{\theta}} \otimes \calL_{\bX_{2},\Exp,B_{\theta}}^{\otimes (-1)}$$
    and 
    $$ \can([L_{\bX_{1},\bX_{2},\Exp}]) = \exp(\rH^1(\tau_{\theta})([L_{\bX_{1},\bX_{2}}])) \quad \text{in} \quad \rH^1(X,B^\times)[\frac{1}{p}].$$

    Moreover, if 
    $$ \rS^{-1}_{\bX_{1},\Exp}(\calE,\theta) \cong \rS^{-1}_{\bX_{2},\Exp}(\calE,\theta),$$
    then there exists an isomorphism of $B_{\theta}$-modules
    $$ \calE \otimes_{B_{\theta}} L_{\bX_{1},\bX_{2},\Exp} \cong \calE.$$
\end{lemma}
\begin{proof}
    Put $B=B_{\theta}$ and $\calB=\nu^*B$. Since 
    $$ \HTlog([\calL_{\bX_{1},\Exp,\theta}]) = \tau_{\theta} = \HTlog([\calL_{\bX_{2},\Exp,\theta}])$$
    by Theorem~\ref{thm:invertibleSheaf_via_Exp}, 
    $[\calL_{\bX_{1},\Exp,\theta}] - [\calL_{\bX_{2},\Exp,\theta}] \in \nu^*\rH^1(X,B^\times)$ by the multiplicative Hodge--Tate sequence in Theorem~\ref{thm:HodgeTate_sequence_via_proet_Picard}. 

    By Definition~\ref{def:reduction_structure_group} and Theorem~\ref{thm:exactSequence_of_reduction}, 
    $\can([\calL_{\bX_{i},\Exp,\theta}]) = \exp(s_{\bX_{i}}(\tau_{\theta}))$ in $\rH^1_{\proet}(X,\calB^\times)[\frac{1}{p}]$. 
    Applying Lemma~\ref{lem:HiggsTate_difference}, we obtain 
    \begin{align*}
        \nu^*\can([L_{\bX_{1},\bX_{2},\Exp}]) 
        = & \can([\calL_{\bX_{1},\Exp,\theta}]) \cdot \can([\calL_{\bX_{2},\Exp,\theta}])^{-1} \\
        = & \exp(s_{\bX_{1}}(\tau_{\theta}) - s_{\bX_{2}}(\tau_{\theta})) \\
        = & \exp(\nu^*\rH^1(\tau_{\theta})([\calL_{\bX_{1}}] - [\calL_{\bX_{2}}])) \\
        = & \exp(\nu^*\rH^1(\tau_{\theta})([L_{\bX_{1},\bX_{2}}])) \\
        = & \nu^*\exp(\rH^1(\tau_{\theta})([L_{\bX_{1},\bX_{2}}]))
    \end{align*}
    in $\rH^1_{\proet}(X,\calB^\times)[\frac{1}{p}]$. 
    Since $\nu^* : \rH^1(X,B^\times)[\frac{1}{p}] \to \rH^1_{\proet}(X,\calB^\times)[\frac{1}{p}]$ is injective, we deduce that 
    $$ \can([L_{\bX_{1},\bX_{2},\Exp}]) = \exp(\rH^1(\tau_{\theta})([L_{\bX_{1},\bX_{2}}])) \quad \text{in} \quad \rH^1(X,B^\times)[\frac{1}{p}].$$

    Equip $\calE\otimes_{B} L_{\bX_{1},\bX_{2},\Exp}$ with the Higgs field induced by the $B$-action. 
    Since $L$ is an invertible $B$-module, the resulting Higgs bundle is locally isomorphic to $(\calE,\theta)$. 
    In particular, its spectral algebra is canonically identified with $B$.
    By Theorem~\ref{thm:pAdicSimpson_Heuer}, we have
    \begin{align*}
        \rS_{\bX_{2},\Exp}^{-1}(\calE \otimes_{B_{\theta}} L_{\bX_{1},\bX_{2},\Exp}) 
        = & \nu^*(\calE \otimes_{B_{\theta}} L_{\bX_{1},\bX_{2},\Exp})\otimes_{\calB} \calL_{\bX_{2},\Exp,\theta} \\
        \cong & \nu^*\calE \otimes_{\calB} (\nu^* L_{\bX_{1},\bX_{2},\Exp}\otimes_{\calB} \calL_{\bX_{2},\Exp,\theta}) \\
        \cong & \nu^*\calE \otimes_{\calB}\calL_{\bX_{1},\Exp,\theta} \\ 
        = & \rS^{-1}_{\bX_{1},\Exp}(\calE , \theta).
    \end{align*}
    Thus, 
    $$ \rS^{-1}_{\bX_{1},\Exp}(\calE,\theta) \cong \rS^{-1}_{\bX_{2},\Exp}(\calE,\theta)$$
    and Theorem~\ref{thm:pAdicSimpson_Heuer} implies 
    $$ \calE \otimes_{B_{\theta}} L_{\bX_{1},\bX_{2},\Exp} \cong \calE.$$
\end{proof}

\begin{theorem}\label{thm:LI_to_CLI}
    Let $X$ be a smooth proper rigid analytic space over $\bfC$, 
    and let $(\calE,\theta)$ be a Higgs bundle on $X$. 
    Let $\bX_{1}$ and $\bX_{2}$ be two flat $B_{2}$-liftings of $X$ such that 
    $$ \rS^{-1}_{\bX_{1},\Exp}(\calE,\theta) \cong \rS^{-1}_{\bX_{2},\Exp}(\calE,\theta) .$$
    Then $\rH^1(\iota_{\theta})([L_{\bX_{1},\bX_{2}}]) = 0$.
\end{theorem}
\begin{proof}
    Choose a finite affinoid open cover $\calU = \{U_{i}\}$ of $X$. 
    Let $(a_{ij}) \in \check{\rZ}^1(\calU, T_{X}(1))$ be a $1$-cocycle representing $[L_{\bX_{1},\bX_{2}}] \in \check{\rH}^1(\calU, T_{X}(1)) = \rH^1(X, T_{X}(1))$. 
    Let $\bD = \Spa(\bfC\langle T \rangle,\calO_{\bfC}\langle T \rangle)$ be the closed unit disc over $\bfC$, 
    and let $\pr_{X} : X \times \bD \to X$ and $\pr_{\bD} : X \times \bD \to \bD$ be the natural projections. 
    For a sufficiently large integer $N$, the power series $\exp(p^NT\tau_{\theta}(a_{ij}))$ converges on the overlap $U_{ij} \times \bD$. 
    The $1$-cocycle $\exp(p^NT\tau_{\theta}(a_{ij})) \in \check{\rZ}^1(\pr_{X}^*\calU, (\pr_{X}^*B)^\times)$ 
    defines an invertible $\pr_{X}^*B$-module $\calL$ on $X \times \bD$. 

    Let $L = L_{\bX_{1},\bX_{2},\Exp}$ be the invertible $B$-module in Lemma~\ref{lem:LI_to_CLI_preliminary}. 
    In $\rH^1(X,B^\times)[\frac{1}{p}]$, we have 
    $$ \can([\calL_{1}]) =  \exp(p^N \rH^1(\tau_{\theta})([L_{\bX_{1},\bX_{2}}])) = p^N\can([L]).$$
    So there exists some $r$ such that 
    $$ \calL_{1}^{\otimes p^r} \cong L^{\otimes p^{N+r}}.$$
    Thus, for any $m \geq r$,
    $$ \calL_{p^m} \cong  (\calL_{1})^{\otimes p^m}\cong L^{\otimes p^{N+m}}.$$

    Consider the sheaf 
    $$ \calF = \pr_{X}^*\calE nd(\calE, \theta) \otimes_{\pr_{X}^*B}\calL.$$ 
    For any $t \in \bD(\bfC)$, we have 
    \begin{align*}
        \calF_{t} \cong & \left(\pr_{X}^*\calE nd(\calE, \theta) \otimes_{\pr_{X}^*B} \calL \right)_{t} \\
        \cong & \calE nd_{B}(\calE) \otimes_{B} \calL _{t} \\ 
        \cong & \calH om_{B}(\calE, \calE \otimes_{B} \calL _{t}).
    \end{align*}
    In particular, $\calF_{0} = \calE nd_{B}(\calE)$. 
    By Lemma~\ref{lem:LI_to_CLI_preliminary}, for any $m \geq r$, we have 
    \begin{align*}
        \calF_{p^{m}} \cong & \calH om_{B}(\calE, \calE \otimes_{B} \calL _{p^{m}}) \\
        \cong & \calH om_{B}(\calE, \calE \otimes_{B} L^{\otimes p^{N+m}}) \\
        \cong & \calE nd_{B}(\calE).
    \end{align*}
    So $h^0(X,\calF_{p^{m}})= h^0(X,\calE nd_{B}(\calE)) = h^0(X,\calF_{0})$. 

    Since $\calF$ is locally isomorphic to $\pr_{X}^*\calE nd(\calE, \theta) $, it is $\pr_{\bD}$-flat. 
    Since $\{p^{m}\}_{m \geq r}$ is Zariski dense in the closed unit disc, the set 
    $$ \{ t \in \bD(\bfC) : h^0(X,\calF_{t}) \geq h^0(X,\calE nd_{B}(\calE)) \}$$ 
    is the whole $\bD(\bfC)$ by the upper-semicontinuity theorem \cite[Lemma~3.20]{Heuer2025_relativeHodgeTateSpectralSequence}. 
    By the upper-semicontinuity theorem again, the set 
    $$ \{ t \in \bD(\bfC) : h^0(X,\calF_{t}) \geq h^0(X,\calE nd_{B}(\calE)) + 1 \}$$
    is a Zariski closed subset of $\bD(\bfC)$ that does not contain $0$. 
    Consequently, there is a Zariski open neighborhood $U$ of $0$ such that 
    $$ h^0(X,\calF_{t}) = h^0(X,\calE nd_{B}(\calE)) $$
    for any $t \in U(\bfC)$. 

    By Grauert's theorem \cite[Proposition~3.15]{Heuer2025_relativeHodgeTateSpectralSequence}, $\pr_{\bD*} \calF$ is a vector bundle on $U$, 
    and for any $t \in U(\bfC)$, the canonical homomorphism 
    $$ (\pr_{\bD*} \calF)_{t} \otimes_{\calO_{\bD,t}}\bfC \xrightarrow[]{} \rH^0(X,\calF_{t})$$
    is an isomorphism. 
    Under the identification
    $$ \rH^0(X,\calF_{0}) = \rH^0(X,\calE nd_{B}(\calE)) = \End_{B}(\calE),$$
    the identity $\id_{\calE} \in \End_{B}(\calE)$ can be lifted to a germ $\psi_{0} \in (\pr_{\bD*} \calF)_{0}$. 
    Since $\pr_{\bD*} \calF$ is a vector bundle on $U$, 
    there exists an analytic open neighborhood $V \subset U$ such that $\psi_{0}$ can be extended to a section 
    $$ \psi \in \Gamma(V, \pr_{\bD*} \calF) = 
    \Hom_{\pr_{X}^*B|_{X\times V}}\left(\pr_{X}^*\calE|_{X \times V}, (\pr_{X}^*\calE \otimes_{\pr_{X}^*B} \calL )|_{X \times V}\right).$$
    Let $Z \subset X \times V$ be the vanishing locus of $\det(\psi)$. 
    Since $X$ is proper, $W = V \setminus \pr_{V}(Z)$ is an analytic open neighborhood of $0$. 
    For every $t \in W(\bfC)$, the homomorphism 
    $$ \psi_{t} : \calE \to \calE \otimes_{B} \calL _{t}$$
    is a homomorphism between vector bundles with nowhere-vanishing determinant, so $\psi_{t}$ is an isomorphism.
    Thus, $\psi$ is an isomorphism on $X \times W$. 

    After base change along the first infinitesimal neighborhood
    $$ \Spa(\bfC\langle T \rangle/(T^2), \calO_{\bfC}+\bfC T) \to \bD$$
    of $0 \in \bD$, we obtain an isomorphism 
    $$ \psi: \calE\langle T \rangle /(T^2) \cong 
    \calE\langle T \rangle /(T^2) \otimes_{B\langle T \rangle /(T^2)} \calL /(T^2)$$
    such that $\psi \equiv \id_{\calE} \pmod{T}$. 
    Writing $\psi |_{U_{i}}= \id + T \psi_{i}$ with $\psi_{i} \in \Gamma(U_{i}, \calE nd(\calE,\theta))$, we obtain 
    $$ (\id + T \psi_{j}) = (\id + p^NT\iota_{\theta}(a_{ij})) (\id + T \psi_{i}).$$
    Comparing the coefficients of $T$ yields
    $$ p^N\iota_{\theta}(a_{ij}) =\psi_{j} - \psi_{i}. $$
    Thus, $(p^N\iota_{\theta}(a_{ij}))$ is a \v{C}ech coboundary. 
    Since $p^N\in\bfC^\times$, $\rH^1(\iota_{\theta})([L_{\bX_{1},\bX_{2}}])=0$.
\end{proof}

\begin{lemma}\label{lem:CLI_to_LI_preliminary}
    Let $X/\bfC$ be a smooth proper rigid space. 
    Let $\bX_{1}$ and $\bX_{2}$ be two flat $B_{2}$-liftings of $X$. 
    Let $B$ be a commutative $\Sym_{\calO_{X}}(T_{X}(1))$-algebra that is coherent and torsion-free as an $\calO_{X}$-module. 
    Assume that $\rH^1(\tau_{B})([L_{\bX_{1},\bX_{2}}]) = 0$ in $\rH^1(X,B)$. 
    Then for any exponential $\Exp$ of $\bfC$, we have an isomorphism of $\calB$-modules
    $$ \calL_{\bX_{1},\Exp,B} \cong \calL_{\bX_{2},\Exp,B}.$$
    Here $\calL_{\bX_{i},\Exp,B}$ is the invertible $\calB$-module constructed in Theorem~\ref{thm:invertibleSheaf_via_Exp}.
\end{lemma}
\begin{proof}
    By Lemma~\ref{lem:HiggsTate_difference}, we have an isomorphism of $\calB$-torsors
    $$ \calL_{\bX_{1},B,\tau_{B}} \cong \calL_{\bX_{2},B,\tau_{B}}.$$
    Then 
    $$ \exp_{*}[t]_{*}\pr_{X}^*\calL_{\bX_{1},B,\tau_{B}}\cong \exp_{*}[t]_{*}\pr_{X}^*\calL_{\bX_{2},B,\tau_{B}},$$
    where $\pr_{X}: X\times  \bG_{\mathrm a}\tau_{B} \to X$ is the projection and $[t]$ denotes multiplication by $t$. 
    This implies that  
    $$ e_{\bX_{1}}|_{ \bG_{\mathrm a}\tau_{B}} = e_{\bX_{2}}|_{ \bG_{\mathrm a}\tau_{B}} : \bG_{\mathrm a}\tau_{B} \to \Pic_{\calB,\proet}[\frac{1}{p}]$$
    Thus, 
    $$ \calP_{\bX_{1}} \times_{\rH^0(X,B\otimes \Omega_{X}(-1)) \otimes \bG_{\mathrm a}} \bG_{\mathrm a}\tau_{B} = 
    \calP_{\bX_{2}} \times_{\rH^0(X,B\otimes \Omega_{X}(-1)) \otimes \bG_{\mathrm a}} \bG_{\mathrm a}\tau_{B}.$$ 
    Denote this common rigid subgroup of $\calP_{\bX_{i},B}$ by $\calQ$. 
    Then $\calQ$ is a locally $p$-divisible commutative rigid analytic group. 
    Indeed, since $[p]^{-1}(\bG_{\mathrm a}) = \bG_{\mathrm a}$,
    $$ [p]: \calP_{\bX_{1}}^0 \times_{\rH^0(X,B\otimes \Omega_{X}(-1)) \otimes \bG_{\mathrm a}} \bG_{\mathrm a}\tau_{B}  \to \calP_{\bX_{1}}^0 \times_{\rH^0(X,B\otimes \Omega_{X}(-1)) \otimes \bG_{\mathrm a}} \bG_{\mathrm a}\tau_{B} $$
    is the base change of $[p]: \calP_{\bX_{1}}^0 \to \calP_{\bX_{1}}^0$. 
    The functoriality of exponential yields a commutative diagram
    $$\begin{tikzcd}
        \bfC \tau_{B} \arrow[d,"\mathrm{incl}"']
        &\Lie(\calQ) \arrow[r,"\Exp_{\calQ}"] \arrow[d,"\mathrm{incl}"] \arrow[l,"\simeq","\rd\HTlog"']
        & \calQ(\bfC) \arrow[d,"\mathrm{incl}"] \\
        \rH^0(X, B \otimes \Omega_{X}(-1) )
        &\Lie(\calP_{\bX_{i}}) \arrow[r,"\Exp_{\calP_{\bX_{i}}}"] \arrow[l,"\simeq","\rd\HTlog"']
        &\calP_{\bX_{i}}(\bfC).
    \end{tikzcd}$$
    By Theorem~\ref{thm:invertibleSheaf_via_Exp}, the invertible $\calB$-modules $\calL_{\bX_{i},\Exp,B}$ have the same isomorphism class 
    \begin{align*}
        [\calL_{\bX_{1},\Exp,B}] = & \Exp_{\calP_{\bX_{1}}}(\tau_{B}) \\ 
        = & \Exp_{\calQ}(\tau_{B}) \\
        = & \Exp_{\calP_{\bX_{2}}}(\tau_{B}) \\ 
        = & [\calL_{\bX_{2},\Exp,B}].
    \end{align*}
    Thus, $\calL_{\bX_{1},\Exp,B} \cong \calL_{\bX_{2},\Exp,B}$. 
\end{proof}

\begin{theorem}\label{thm:CLI_to_LI}
    Let $X$ be a smooth proper rigid analytic space over $\bfC$, 
    and let $(\calE,\theta)$ be a Higgs bundle on $X$. 
    Let $\bX_{1}$ and $\bX_{2}$ be two flat $B_{2}$-liftings of $X$ such that $\rH^1(\iota_{\theta})([L_{\bX_{1},\bX_{2}}]) = 0$.
    Then 
    $$ \rS^{-1}_{\bX_{1},\Exp}(\calE,\theta) \cong \rS^{-1}_{\bX_{2},\Exp}(\calE,\theta) .$$
\end{theorem}
\begin{proof}
    Let $\bX_{1}$ and $\bX_{2}$ be two flat $B_{2}$-liftings of $X$. 
    Choose an affinoid open covering $\calU=\{U_{i}\}$ and a $1$-cocycle $(a_{ij}) \in \check{Z}^1(\calU,T_{X}(1))$ representing the torsor $L_{\bX_{1},\bX_{2}}$. 
    Then there exists a $0$-cochain $(b_{i}) \in \check{\rC}^0(\calU, \calE nd(\calE,\theta))$ such that 
    $$  b_{j}|_{U_{ij}} - b_{i}|_{U_{ij}} = \iota_{\theta}(a_{ij}) \in \Gamma(U_{ij},B_{\theta}).$$ 
    Consider the commutative $B_{\theta}|_{U_{i}}$-algebra $B_{\theta}|_{U_{i}}[b_{i}] \subset \calE nd((\calE,\theta)|_{U_{i}})$. 
    Since $b_{j}|_{U_{ij}} - b_{i}|_{U_{ij}} \in \Gamma(U_{ij},B_{\theta})$, we have 
    $$ B_{\theta}|_{U_{ij}}[b_{i}|_{U_{ij}}] = B_{\theta}|_{U_{ij}}[b_{j}|_{U_{ij}}].$$
    So we can glue $B_{\theta}|_{U_{i}}[b_{i}]$ to a commutative $B_{\theta}$-algebra $B' \subset \calE nd(\calE, \theta)$. 
    Then we have 
    $$ \tau_{B'}(a_{ij}) = b_{j}|_{U_{ij}} - b_{i}|_{U_{ij}}.$$ 
    That is, $\rH^1(\tau_{B'})([L_{\bX_{1},\bX_{2}}])=0$ in $\rH^1(X,B')$. 
    By the Hamilton--Cayley theorem, $B'$ is a coherent $\calO_{X}$-algebra. 
    Since $B' \subset \calE nd(\calE, \theta)$, it is a torsion-free $\calO_{X}$-algebra. 
    So we may apply Theorem~\ref{thm:invertibleSheaf_via_Exp} to $B'$. 
    By Lemma~\ref{lem:CLI_to_LI_preliminary}, we have 
    $$ \calL_{\bX_{1},\Exp,B'} \cong \calL_{\bX_{2},\Exp,B'}.$$
    By the functoriality part of Theorem~\ref{thm:invertibleSheaf_via_Exp} and the construction of the $p$-adic Simpson functor in Theorem~\ref{thm:pAdicSimpson_Heuer}, we have 
    $$ \calL_{\bX_{i},\Exp,B'} \cong \calL_{\bX_{i},\Exp,B} \otimes_{\calB}\calB',$$
    where $\calB'=\nu^*B'$. Thus,
    \begin{align*}
        \rS_{\bX_{1},\Exp}^{-1}(\calE,\theta) \cong & \nu^*\calE \otimes_{\calB} \calL_{\bX_{1},\Exp,B} \\
        \cong & \nu^*\calE \otimes_{\calB'} \calL_{\bX_{1},\Exp,B'} \\
        \cong & \nu^*\calE \otimes_{\calB'} \calL_{\bX_{2},\Exp,B'} \\
        \cong & \nu^*\calE \otimes_{\calB} \calL_{\bX_{2},\Exp,B} \\
        \cong & \rS_{\bX_{2},\Exp}^{-1}(\calE,\theta).  
    \end{align*}
\end{proof}

\begin{corollary}\label{cor:GmStability_of_LI}
    Let $X/\bfC$ be a smooth proper rigid analytic space. 
    Let $(\calE, \theta)$ be a lift-independent Higgs bundle on $X$. 
    Then for any $\lambda \in \bfC$, the Higgs bundle $(\calE, \lambda\theta)$ is also lift-independent. 
\end{corollary}
\begin{proof}
    By Example~\ref{eg:CLI_Higgs}, we may assume $\lambda \neq 0$. 
    Then $\calE nd(\calE, \lambda\theta) = \calE nd(\calE, \theta) $ and $\iota_{\lambda\theta}=\lambda\iota_{\theta}$. 
    By Theorem~\ref{thm:LI_to_CLI}, $(\calE, \theta)$ is cohomologically lift-independent, 
    so $(\calE, \lambda \theta)$ is also cohomologically lift-independent. 
    Applying Theorem~\ref{thm:CLI_to_LI} yields the lift-independence of $(\calE, \lambda \theta)$. 
\end{proof}

\bibliographystyle{alpha}
\bibliography{ref}

\end{document}